\documentclass[11pt,twoside,a4paper,reqno]{amsart}
\pdfoutput=1

\usepackage[english]{babel}
\usepackage[T1]{fontenc}
\usepackage[utf8]{inputenc}
\usepackage{amsmath,amssymb}
\usepackage{xcolor}
\definecolor{mymauve}{rgb}{0.4,0,1}
\usepackage[hidelinks,hypertexnames=false]{hyperref}
\hypersetup{
  colorlinks   = true,
  urlcolor     = blue,
  linkcolor    = blue,
  citecolor    = mymauve
}
\usepackage{amsthm}
\usepackage[margin=1in]{geometry}
\theoremstyle{plain}
\newtheorem{theorem}{Theorem}[section]

\let\emptyset\varnothing

\title{The Casacuberta--Dicks conjecture}
\author[I. Sadofschi Costa]{Iv\'an Sadofschi Costa}
\address{Departamento de Matem\'atica - IMAS\\
 FCEyN, Universidad de Buenos Aires. Buenos Aires, Argentina.}
\email{isadofschi@dm.uba.ar}



\begin{document}

\begin{abstract}
We complete the proof of the Casacuberta--Dicks conjecture: every action of a finite group on a contractible $2$-dimensional complex
has a fixed point. For finite $2$-complexes this was proved in a series of two papers by the author and Piterman.
The three ingredients in the proof are the finite case of the Casacuberta--Dicks conjecture, Whitehead's asphericity conjecture,
which was recently proved by Bartholdi, Ionin, Kuzminskiy and Mikhailov, and finally a tower argument.
\end{abstract}

\maketitle

\section{Introduction}

Casacuberta and Dicks conjectured that a finite group acting on a contractible $2$-complex has a fixed point~\cite{CD}.
For finite complexes, this was also posed as a question by Aschbacher and Segev~\cite[Question 3]{AS}.
The Casacuberta--Dicks conjecture was proved for finite $2$-complexes in a series of two papers,
the first by the author~\cite{SC} and the second by Piterman and the author~\cite{PSC};
the proof uses the classification by Oliver and Segev~\cite{OS} of the finite groups that act without fixed points on
finite acyclic $2$-complexes, and hence the classification of the finite simple groups.
The infinite case remained open.

The celebrated Whitehead asphericity conjecture~\cite{Whitehead41} states that every subcomplex of an aspherical $2$-complex is aspherical.
Very recently Bartholdi, Ionin, Kuzminskiy and Mikhailov have proved it:

\begin{theorem}[{\cite[Corollary B]{BIKM}}]\label{bikm}
Every connected subcomplex of a contractible $2$-complex is aspherical, and its fundamental group is
locally indicable.
\end{theorem}

Their proof uses the Kervaire--Laudenbach--Howie conjecture on the solvability of nonsingular systems of equations over groups,
which was stated by Howie in~\cite{Howie81} and recently proved by OpenAI~\cite{OAI}.

In this note we deduce the Casacuberta--Dicks conjecture from its finite case and Whitehead's conjecture:

\begin{theorem}\label{main}
Let $G$ be a finite group and let $X$ be a contractible $G$-complex of dimension at most $2$. Then
$X^G\neq\emptyset$.
\end{theorem}

The proof of Theorem~\ref{main} uses only the first assertion of Theorem~\ref{bikm}, and only for finite subcomplexes.
The method is that of towers, due to Howie~\cite{Howie81}; see also~\cite{HMP} for towers in the equivariant setting.

\section{Proof of Theorem~\ref{main}}

A \emph{$G$-complex} is a CW complex with an action of $G$ by homeomorphisms that permute the
open cells, and such that an element leaving a cell invariant fixes it pointwise.
A complex is \emph{combinatorial} if its $2$-cells are attached along closed edge paths.
A map between combinatorial complexes is combinatorial if it sends each open cell homeomorphically onto an
open cell.

\begin{theorem}[{\cite[Theorem A]{SC},~\cite{PSC}}]\label{finite}
Every action of a finite group on a finite contractible $G$-complex of dimension at most $2$ has a
fixed point.
\end{theorem}

Recall that the universal cover of a connected aspherical CW complex is contractible.

\begin{proof}[Proof of Theorem~\ref{main}]
Suppose a finite group $G$ acts on a contractible $2$-complex $X$ without fixed points.
Without loss of generality we can assume that $X$ is a combinatorial $2$-complex.

The first step is to take a finite connected $G$-subcomplex $Y\subseteq X$.
We choose a vertex $v$ and take $Y$ as the union of the $G$-translates of an edge path
that passes through all the vertices $gv$, $g\in G$.
Now let $\gamma_1,\dots,\gamma_r$ be closed edge paths generating $\pi_1(Y)$.
Since $X$ is simply connected, each $\gamma_i$ bounds a disc diagram $\varphi_i\colon D_i\to X$.
Let $Z_0$ be the complex obtained from $Y$ by attaching the copies $\{g\}\times D_i$, $g\in G$,
the boundary of $\{g\}\times D_i$ being mapped to $Y$ by $g\gamma_i$.
Then $Z_0$ is a finite simply connected $G$-complex, and the inclusion of $Y$
together with the maps $g\varphi_i$ define a combinatorial $G$-map $f_0\colon Z_0\to X$.

We now apply Howie's tower argument.
Put $K_0=f_0(Z_0)$, a finite connected $G$-subcomplex of $X$.
Inductively, suppose that $K_i$ is a finite connected $G$-complex and $f_i\colon Z_0\to K_i$ is a surjective combinatorial $G$-map.
If $K_i$ is not simply connected, let $p_i\colon\widetilde{K_i}\to K_i$ be the universal covering.
Since $Z_0$ is simply connected we can lift $f_i$ to $f_{i+1}\colon Z_0\to\widetilde{K_i}$.
Define $K_{i+1}=f_{i+1}(Z_0)$.
Then $K_{i+1}$ is finite because $Z_0$ is.
For $g\in G$ there is a unique lift $\tilde g$ of $g$ to $\widetilde{K_i}$ with $\tilde gf_{i+1}=f_{i+1}g$,
and $g\mapsto\tilde g$ is a homomorphism.
So $G$ acts on $\widetilde{K_i}$, the complex $\widetilde{K_i}$ is a $G$-complex, and $f_{i+1}$ and $p_i$ are $G$-maps.
Then $K_{i+1}$ is a finite connected $G$-subcomplex of $\widetilde{K_i}$.
The covering $p_i$ maps $K_{i+1}$ onto $K_i$, cell onto cell.
If the two complexes had the same number of cells, the restriction $p_i\colon K_{i+1}\to K_i$ would be a homeomorphism and its inverse a section of the universal
covering of $K_i$, which is impossible since $K_i$ is not simply connected.
So $K_{i+1}$ has more cells than $K_i$.
Since the number of cells of $K_i$ is at most that of $Z_0$, the construction stops at some step $\ell$,
and thus $K_\ell$ must be simply connected.
Each $K_i$ has a $G$-map to $X$, so the action of $G$ on $K_i$ is fixed point free.

We will now show by induction that $K_0,\dots,K_{\ell-1}$ are aspherical.
The complex $K_0$ is a connected subcomplex of the contractible $2$-complex $X$, so it is aspherical by Theorem~\ref{bikm}.
If $K_i$ is aspherical and $i<\ell$, then $\widetilde{K_i}$ is a contractible $2$-complex,
and its connected subcomplex $K_{i+1}$ is aspherical again by Theorem~\ref{bikm}.

To conclude, let $C=X$ if $\ell=0$ and $C=\widetilde{K_{\ell-1}}$ otherwise.
Then $C$ is a contractible $2$-complex and $K_\ell\subseteq C$ is a simply connected subcomplex.
Since $C$ has dimension at most $2$, we have $H_2(K_\ell)\subseteq H_2(C)=0$, and thus $K_\ell$ is contractible.
Therefore $K_\ell$ is a finite contractible $G$-complex of dimension at most $2$ on which $G$
acts without fixed points, contradicting Theorem~\ref{finite}.
\end{proof}

\section{Formal verification}

We formalized the proof of the Casacuberta--Dicks conjecture in Lean~4~\cite{CDlean}.
For Theorem~\ref{bikm} we use the formalization by its authors~\cite{BIKMlean}.
As part of this work we also formalized most of~\cite{OS,SC,PSC} and their dependencies.
The only extra hypothesis is the classification of the finite simple groups, in the form stated in
the Tau Ceti library~\cite{TauCeti}. The classification itself was formalized by AxiomMath~\cite{AxiomCFSG}; we keep it as a hypothesis to avoid depending on their whole repository, but we
do use parts of it, mostly certificates about specific groups.
The formalization also relies on Mathlib~\cite{Mathlib}.

\section*{Use of AI tools}

The results of this note were obtained using Claude, a large language model developed by Anthropic,
under the direction of the author.
The deduction of Theorem~\ref{main} from Theorems~\ref{bikm} and~\ref{finite} was produced with Claude Fable~5.2.
The Lean formalization of this deduction and of Theorem~\ref{finite} was written with Claude Opus~5.5, Claude Sonnet~5.5 and Claude Fable~5.2.
Claude was also used to prepare the manuscript.
The author takes full responsibility for the content of this note.

\bibliographystyle{alpha}
\bibliography{references}

\end{document}